\documentclass[twoside,12pt,a4paper]{article}
\usepackage[T1]{fontenc}
\usepackage{lmodern,mathrsfs,amsmath,amssymb,amsthm,mathtools}
\usepackage{graphicx,color}
\usepackage[top=2cm,bottom=2.5cm,left=2.5cm,right=2.5cm]{geometry}
\usepackage{microtype}
\usepackage[hidelinks]{hyperref}
\numberwithin{equation}{section}

\newtheorem{case}{Case}
\newtheorem{theorem}{Theorem}
\newtheorem{conjecture}{Conjecture}
\newtheorem{lemma}{Lemma}

\theoremstyle{definition}

\theoremstyle{remark}

\newcommand{\R}{\mathbb R}
\newcommand{\ip}[2]{\langle #1,#2\rangle}
\newcommand{\tr}{\operatorname{tr}}
\newcommand{\one}{\mathbf 1}
\newcommand{\OA}{\mathcal O_A}
\title{\textbf{Ten-point spherical designs and an antipodal-simplex minimizing phase}%
\thanks{Supported by the National Natural Science Foundation of China
(Nos.~12471329 and 12061059).}}
\author{Chuang Zhong\footnote{School of Mathematics and Statistis, Qinghai Normal University, Xining, Qinghai 810008, China. {\tt zhongchuang1998@163.com}},\ \
Masaki Kashima\footnote{Corresponding author: Faculty of Science and Technology, Keio University, Yokohama, Kanagawa, Japan. {\tt  masaki.kashima10@gmail.com}},\ \
Ping Li\footnote{School of Mathematics and Statistics, Shaanxi Normal University, Xi’an, Shaanxi, China. {\tt  lp-math@snnu.edu.c}},\ \
Yaping Mao\thanks{Academy of Plateau Science and Sustainability,
and School of Mathematics and Statistics, Qinghai Normal University,
Xining, Qinghai 810008, China.
{\tt yapingmao@outlook.com; myp@qhnu.edu.cn}}}
\date{}
\hypersetup{pdftitle={Ten-point spherical designs and an antipodal-simplex minimizing phase},
pdfauthor={Yaping Mao},pdfsubject={Analytic manuscript, version v011}}
\begin{document}
\maketitle
\begin{abstract}
For a ten-point configuration \(X=\{x_1,\ldots,x_{10}\}\) on the unit sphere \(S^3\), the energy associated with a pair potential \(f\) is
\(E_f(X)=\sum_{i<j}f(\|x_i-x_j\|^2)\).
Write \(M_k(X)=\sum_{i<j}(1+\langle x_i,x_j\rangle)^k\).
Cohn and Woo conjectured that, for every completely monotonic pair potential, at least one of the Petersen code and the orthogonal pentagon code minimizes the energy.
We disprove this conjecture by showing that, for every integer \(k\ge14\) and an explicit interval of \(\lambda>0\), the completely monotonic potential
\(f(r)=(2-r/2)^3+\lambda(2-r/2)^k\)
gives the antipodal regular four-simplex strictly lower energy than both proposed candidates.
We also prove that every ten-point spherical three-design is congruent to either the antipodal regular four-simplex or the orthogonal pentagon code.
Finally, we establish that the antipodal regular four-simplex uniquely minimizes \(M_3+\lambda M_k\), up to congruence, for all sufficiently small \(\lambda>0\).
\\[2mm]
\end{abstract}

\section{Introduction}
The problem of distributing finitely many points on a sphere has several
different forms. One may maximize the smallest distance between points,
minimize the energy of a prescribed pair potential, or require exact
integration of low-degree polynomials. These criteria are related, but
they need not select the same configurations. We study these differences for ten points on $S^3$.

For $x,y\in\R^d$, write $\ip{x}{y}=\sum_{a=1}^d x_ay_a$ and
$\|x\|=\sqrt{\ip{x}{x}}$. The unit sphere is
$S^{d-1}=\{x\in\R^d:\|x\|=1\}$. A spherical code is a finite subset
$C\subseteq S^{d-1}$. For $|C|\ge2$, its squared minimum distance is
$\delta(C)^2=\min\{\|x-y\|^2:x,y\in C,\ x\ne y\}$.
An optimal $N$-point code maximizes this quantity among codes of
cardinality $N$. Equivalently, it minimizes the largest inner product
between distinct points, because
$\|x-y\|^2=2-2\ip{x}{y}$.
The notation $(d,N,\rho)$-code means that the ambient dimension is $d$,
the code has $N$ points, and all distinct-point inner products are at
most $\rho$.

For a real-valued pair potential $f$ on $(0,4]$, its energy is
\[
 E_f(C)=\sum_{\{x,y\}\subseteq C} f(\|x-y\|^2),
\]
where the sum is over unordered two-element subsets. A potential is
\emph{completely monotonic} if it is smooth on $(0,4)$ and
$(-1)^j f^{(j)}(r)\ge0$ for every integer $j\ge0$ and $0<r<4$,
with the appropriate continuous endpoint values when used at $r=4$.
A code is \emph{universally optimal} if it minimizes $E_f$
among all codes of the same size on the same sphere for every such
potential. This is stronger than minimum-distance optimality.

Delsarte, Goethals, and Seidel \cite{DGS} developed the connections
between spherical codes, polynomial quadrature, and orthogonal
polynomials. Cohn and Kumar \cite{CK} used linear programming bounds
to establish universal optimality for a broad class of configurations,
including the $E_8$ roots and the minimal vectors of the Leech lattice.
Their work shows how design identities and a small number of distances
can force simultaneous optimality for many potentials.

Two-point linear programming bounds use the distribution of pair inner
products. Three-point bounds additionally use the three inner products
in a triple and positive semidefinite matrix constraints. A real symmetric
matrix $B$ is positive semidefinite when $z^{\mathsf T}Bz\ge0$ for every
real column vector $z$. Bachoc and Vallentin \cite{BVbounds} developed
semidefinite bounds for spherical codes. They subsequently proved that
the Petersen code is the unique optimal $(4,10,\frac{1}{6})$-code
\cite{BVten}. 

Ballinger, Blekherman, Cohn, Giansiracusa, Kelly, and Sch\"urmann
\cite{BBCKS} studied energy-minimizing configurations.
Their discussion of $2d+2$ points includes the antipodal simplex,
also called the \emph{diplo-simplex}, and the competing ten-point
configurations in dimension four. Thus the geometric configurations
used below are classical, and the issue here is which potentials select them.

Cohn and Woo \cite{CW} adapted three-point bounds to
energy minimization. In the ten-point problem on $S^3$,
two natural configurations are the Petersen code $P$,
formed by the normalized edge midpoints of a regular
four-simplex, and the orthogonal pentagon code $O$,
consisting of two regular pentagons in mutually
orthogonal planes. They proposed the following
conjecture concerning energy minimization. 
\begin{conjecture}\label{con-1}
For every completely monotonic potential function
$f:(0,4]\to\mathbb R$, at least one of the Petersen code
and the orthogonal pentagon code minimizes the energy
$E_f$ among all ten-point codes on $S^3$.
\end{conjecture}
Cohn and Woo also identified positive mixtures of
lower- and higher-degree power potentials as key cases in their proposed approach.

Our structural argument uses spherical designs. If $\sigma$ is the
rotation-invariant probability measure on $S^{d-1}$, a finite code
$C$ is a \emph{spherical $t$-design} when
\[
 \frac1{|C|}\sum_{x\in C}p(x)=\int_{S^{d-1}}p(x)\,d\sigma(x)
\]
for every real polynomial $p$ of total degree at most $t$.
Bajnok \cite{Bajnok} gave explicit constructions
of spherical three-designs, including ten-point examples on $S^3$.
Sloane, Hardin, and Cara \cite{SHC} also list the ten-point
diplo-simplex as a three-design in their study of four-dimensional
designs. 
The classification proved below concerns every ten-point three-design,
rather than the existence of examples of that size.

Recently, Misawa, Munemasa, and Sawa \cite{MMS} determines the
smallest non-antipodal configurations whose averages vanish in the
odd harmonic degrees $1,3,\ldots,2m-1$, and the minimum size is $2m+1$.
A polynomial $p$ is harmonic when its Laplacian
$\Delta p=\sum_a\frac{\partial^2p}{\partial x_a^2}$ is zero.
For $m=2$, these odd-degree requirements are weaker than a full
spherical three-design condition, which also prescribes the second moment.

We now fix the notation used throughout the paper. All point
configurations lie on $S^3\subseteq\R^4$. For
an ordered tuple $X=(x_1,\ldots,x_{10})$ in the compact space
$\mathcal M=(S^3)^{10}$, define the $k$th power energy by
\[
 M_k(X)=\sum_{1\le i<j\le10}(1+\ip{x_i}{x_j})^k,
\]where $k\ge1$.
The sum has $45=\binom{10}{2}$ terms. 
For a potential continuous at zero we similarly use
$E_f(X)=\sum_{i<j}f(\|x_i-x_j\|^2)$ on $\mathcal M$.
Note that $(2-\frac{r}{2})^k$ has energy $M_k$.
Let $\mathrm O(4)=\{Q\in\R^{4\times4}:Q^{\mathsf T}Q=I_4\}$,
where $B^{\mathsf T}$ denotes the transpose of a matrix $B$ and $I_d$
the $d\times d$ identity matrix. Tuples $X,Y$ are \emph{congruent},
written $X\cong Y$, if $x_i=Qy_{\pi(i)}$ for some
$Q\in\mathrm O(4)$ and permutation $\pi$ of $\{1,\ldots,10\}$.
Every uniqueness statement uses this equivalence. A code is
\emph{antipodal} if it contains $-x$ whenever it contains $x$.
For a tuple $X\in\mathcal M$, define its first three moment tensors by
$s(X)=\sum_i x_i$, $S(X)=\sum_i x_ix_i^{\mathsf T}$, and
$T(X)=\sum_i x_i^{\otimes3}$. The third tensor power has entries
$(x^{\otimes3})_{abc}=x_ax_bx_c$, for $1\le a,b,c\le4$.
Central symmetry of the sphere makes its odd moments zero;
rotation invariance and unit norm make its second moment $I_4/4$.
Since monomials of degrees at most three span the corresponding
polynomial space, the spherical three-design conditions for ten
equal-weight points are exactly
\begin{equation}\label{eq:design}
 \sum_i x_i=0,\qquad
 \sum_i x_ix_i^{\mathsf T}=\frac52I_4,\qquad
 \sum_i x_i^{\otimes3}=0.
\end{equation}
We use the same term initially for tuples satisfying these identities.
For a square matrix $B$, $\tr B$ denotes its trace. The Frobenius
norm is $\|B\|_F^2=\sum_{a,b}B_{ab}^2$, and tensor norms mean the
analogous sums over all entries. These conventions also specify
the Euclidean inner products used for derivatives of the moment tensors.
For convenience, we represent \(\mathbb R^4\) by the four-dimensional subspace
\[
H=\left\{y\in\mathbb R^5:\sum_{i=1}^5y_i=0\right\}.
\]
This representation preserves lengths and inner products. Let
$A=\{\pm u_1,\ldots,\pm u_5\}$, where $u_i=\sqrt{\frac54}\left(e_i-\frac15\one\right)$ with $1\le i\le5$.
Here $e_i$ are the coordinate vectors and $\one=(1,1,1,1,1)^{\mathsf T}$.
Since $\|u_i\|=1$,
$\langle u_i,u_j\rangle=-\frac14$ for $i\ne j$ and $\sum_{i=1}^5u_i=0$, it follows that  the five points $(u_1,\ldots,u_5)$ are the vertices of a regular four-simplex centered at the origin.

The two proposed configurations have realizations
\[
 P=\left\{\sqrt{\frac23}(u_i+u_j):1\le i<j\le5\right\}
\]
and
 $$O={}\{(\cos(\frac{2\pi j}{5}),\sin(\frac{2\pi j}{5}),0,0):0\le j<5\}
 {}\cup\{(0,0,\cos(\frac{2\pi j}{5}),\sin(\frac{2\pi j}{5})):0\le j<5\}.$$
The set $P$ consists of the normalized edge midpoints of the simplex.
Two of its points have inner product $-\frac{2}{3}$ exactly when their
two-element index sets are disjoint, and then joining such pairs gives the
Petersen graph. The set $O$ consists of two
regular pentagons in the two orthogonal coordinate planes.
When a set such as $A,P,O$ is used in an expression involving
tuples, choosing any ordering of its points does not change the energies.

For $k\ge1$, let
$a_k=20\left[\left(\frac54\right)^k+\left(\frac34\right)^k\right]$,
$p_k=30\left(\frac76\right)^k+15\left(\frac13\right)^k$ and
 $o_k=25+10\left[\left(\frac{3+\sqrt5}{4}\right)^k+\left(\frac{3-\sqrt5}{4}\right)^k\right]$.

In this paper, we first classify the ten-point
spherical three-designs.

\begin{theorem}\label{thm:classification}
Every tuple in $\mathcal M$ satisfying \eqref{eq:design} has distinct
points and is congruent to $A$ or $O$.
\end{theorem}

Now, we show that the antipodal regular four-simplex
has strictly lower energy than both configurations
proposed in Conjecture~\ref{con-1} for a family of
completely monotonic potentials. 

\begin{theorem}\label{thm:counterexample}
For every integer $k\ge14$, both $C_k=a_k-p_k$ and $o_k-a_k$ are
positive. If $0<\lambda<\frac{25}{36C_k}$, then
\[
 M_3(A)+\lambda M_k(A)
 <\min\{M_3(P)+\lambda M_k(P),\,M_3(O)+\lambda M_k(O)\}.
\]
The potential $f_{k,\lambda}(r)=(2-\frac{r}{2})^3+\lambda(2-\frac{r}{2})^k$
is completely monotonic. 
\end{theorem}

Theorem~\ref{thm:counterexample} disproves
Conjecture~\ref{con-1}, but it only compares
the energies of three specific configurations.
Next, we will show that these are precisely the
configurations minimizing $M_3$.
Using this classification and a rigidity
estimate near $A$, we establish a global
energy comparison between $A$ and arbitrary
configurations in $\mathcal M$.

\begin{theorem}\label{thm:global}
For every integer $k\ge14$, there exists a finite $K_k>0$ such that
\[
 M_k(A)-M_k(X)\le K_k\left(M_3(X)-\frac{95}{2}\right)
 \qquad(X\in\mathcal M),
\]
with equality only when $X$ is congruent to $A$. Therefore $A$
uniquely minimizes $M_3+\lambda M_k$ on $\mathcal M$ whenever
$0<\lambda\le1/K_k$.
\end{theorem}

\section{Classification of ten-point spherical three-designs}
In this section, all ten-point spherical three-designs are classified. The proof uses the following vector form of Edmonds' matroid partition theorem \cite{Edmonds}.

\begin{lemma}\label{lem:partition}
Let $E$ be a finite index set, let $(v_e)_{e\in E}$
be a family of vectors in a finite-dimensional
vector space $V$, and let $q$ be a positive integer.
If
 $|F|\le q\dim\operatorname{span}\{v_e:e\in F\}$
with $F\subseteq E$,
then $E$ can be partitioned into $q$ sets on each of which the vectors
are linearly independent. Empty parts are permitted.
\end{lemma}

We next use the second-moment condition to bound the
number of points lying in a subspace. For
$X=(x_1,\ldots,x_{10})\in\mathcal M$, let
$S(X)=\sum_{i=1}^{10}x_ix_i^{\mathsf T}$.
For a linear subspace $W\subseteq\R^4$, let
$\Pi_W$ denote the orthogonal projection onto $W$.

\begin{lemma}\label{lem:occupancy}
Suppose $X$ has distinct points and $S(X)=\frac{5}{2}I_4$. For any linear
subspace $W\subseteq\R^4$,
 $|X\cap W|\le\frac52\dim W$.
If equality holds, every point outside $W$ is orthogonal to $W$.
\end{lemma}
\begin{proof}
Let $r=\dim W$. Since $\Pi_W$ is the orthogonal
projection onto $W$, we have
$\Pi_W^{\mathsf T}=\Pi_W$ and $\Pi_W^2=\Pi_W$.
Thus, for every $x_i\in X$,
\[
\begin{aligned}
\|\Pi_Wx_i\|^2
&=(\Pi_Wx_i)^{\mathsf T}(\Pi_Wx_i)\\
&=x_i^{\mathsf T}\Pi_W^{\mathsf T}\Pi_Wx_i\\
&=x_i^{\mathsf T}\Pi_Wx_i\\
&=\operatorname{tr}(\Pi_Wx_ix_i^{\mathsf T}),
\end{aligned}
\]
where the last equality follows from the cyclic
property of the trace.

Summing over all points of $X$ and using
$S(X)=\frac52I_4$, we obtain
\[
\begin{aligned}
\sum_i\|\Pi_Wx_i\|^2
&=\sum_i\operatorname{tr}
  (\Pi_Wx_ix_i^{\mathsf T})\\
&=\operatorname{tr}\left(
  \Pi_W\sum_i x_ix_i^{\mathsf T}\right)\\
&=\operatorname{tr}(\Pi_WS(X))\\
&=\frac52\operatorname{tr}(\Pi_W).
\end{aligned}
\]
Since $\Pi_W$ acts as the identity on $W$
and as zero on $W^\perp$, its matrix
with respect to an orthonormal basis adapted
to $\mathbb R^4=W\oplus W^\perp$ is
\[
\begin{pmatrix}
I_r&0\\
0&0
\end{pmatrix}.
\]
Hence $\operatorname{tr}(\Pi_W)=r$, and therefore
$\sum_i\|\Pi_Wx_i\|^2=\frac52r$.

For every $x_i\in W$, we have
$\Pi_Wx_i=x_i$. Since $x_i$ is a unit
vector, it follows that
$\|\Pi_Wx_i\|^2=1$.
Moreover, $\|\Pi_Wx_i\|^2\ge0$
for every $x_i\notin W$. Therefore,
\[
\begin{aligned}
\frac52r
&=\sum_i\|\Pi_Wx_i\|^2\\
&=\sum_{x_i\in W}\|\Pi_Wx_i\|^2
  +\sum_{x_i\notin W}\|\Pi_Wx_i\|^2\\
&=|X\cap W|
  +\sum_{x_i\notin W}\|\Pi_Wx_i\|^2\\
&\ge |X\cap W|.
\end{aligned}
\]
Thus
$|X\cap W|\le\frac52r=\frac52\dim W$.

Suppose equality holds. Then
$|X\cap W|=\frac52r$,
and the preceding identity yields
$\sum_{x_i\notin W}\|\Pi_Wx_i\|^2=0$.
Since each summand is nonnegative,
we must have
$\|\Pi_Wx_i\|^2=0$
for every $x_i\notin W$.
Hence $\Pi_Wx_i=0$ for every
$x_i\notin W$. Since the kernel of
the orthogonal projection $\Pi_W$
is $W^\perp$, we obtain
$x_i\in W^\perp$
for every $x_i\notin W$.
Therefore, every point outside $W$
is orthogonal to $W$.
\end{proof}

\begin{lemma}\label{lem:delete}
Suppose $X$ has distinct points and satisfies \eqref{eq:design}.
Delete every antipodal pair, and call the remaining set $Y$.
Then either $Y$ is empty, or $Y=X$ and $X$ consists of five points
in each of two orthogonal planes through the origin.
\end{lemma}
\begin{proof}
The number $m=|Y|$ is even and at most ten. No two points in $Y$
are parallel. Since $X$ satisfies the third-moment condition $\sum_{x\in X}x^{\otimes3}=0$, we have $\sum_{x\in X}F(x)=0$ for every homogeneous cubic polynomial $F$. Indeed, every such polynomial is a linear combination of monomials of the form $x_ax_bx_c$, and the sum of each of these monomials over $X$ is zero by the third-moment condition. Moreover, since $F$ is homogeneous of degree three, then $F(-x)=(-1)^3F(x)=-F(x)$. Thus, each deleted antipodal pair $\{x,-x\}$ contributes $F(x)+F(-x)=0$. Hence, after removing all antipodal pairs, the remaining set $Y$ still satisfies $\sum_{y\in Y}F(y)=0$ for every homogeneous cubic polynomial $F$.

We first claim that every $p\in Y$ belongs to a two-dimensional linear subspace containing at least five points of $Y$.
Suppose, to the contrary, that there exists $p\in Y$ such that no two-dimensional linear subspace containing $p$ contains five points of $Y$. Consider the quotient map $\pi:\mathbb R^4\longrightarrow \mathbb R^4/\mathbb Rp$, where $\mathbb Rp=\{\alpha p:\alpha\in\mathbb R\}$. The quotient map identifies two vectors whose difference is a scalar multiple of $p$. Its kernel is $\mathbb Rp$, which has dimension one because $p$ is a unit vector. Hence $\dim(\mathbb R^4/\mathbb Rp)=4-1=3$.

To apply Lemma~\ref{lem:partition} with $q=3$,
we verify its condition for the projected family
$(\pi(y))_{y\in Y\setminus\{p\}}$.
First, every projected vector is nonzero.
Indeed, if $\pi(y)=0$, then $y\in\mathbb Rp$.
Since both $y$ and $p$ are unit vectors,
this implies $y=p$ or $y=-p$.
The first possibility is excluded because
$y\in Y\setminus\{p\}$, while the second
is impossible because $Y$ contains no
antipodal pair.

Let $B\subseteq Y\setminus\{p\}$.
If $B$ is empty, then
$|B|=0=3\dim\operatorname{span}\pi(B)$.
Suppose that $B$ is nonempty, and let $r=\dim\operatorname{span}\{\pi(y):y\in B\}$. Since every projected vector is nonzero and the quotient space has dimension three, we have \(1\le r\le3\).

Let $W_B=\pi^{-1}\bigl(\operatorname{span}\{\pi(y):y\in B\}\bigr)$. This is a linear subspace of $\mathbb R^4$ containing both $p$ and every point of $B$. We claim that $\dim W_B=r+1$. To see this, choose $y_1,\ldots,y_r\in B$ whose projections form a basis of the projected span. Then $p,y_1,\ldots,y_r$ are linearly independent. Indeed, a relation $\alpha p+\sum_{j=1}^r\beta_jy_j=0$ projects to $\sum_{j=1}^r\beta_j\pi(y_j)=0$. The independence of the projected vectors gives $\beta_1=\cdots=\beta_r=0$, and then $\alpha=0$ since \(p\ne0\). Furthermore, every vector of $W_B$ differs from a linear combination of $y_1,\ldots,y_r$ by a scalar multiple of $p$. Thus these \(r+1\) vectors span $W_B$, proving $\dim W_B=r+1$.

We consider the three possible values of \(r\).
If \(r=1\), then $W_B$ is a two-dimensional subspace containing \(p\) and all points of \(B\). By our assumption on \(p\), this subspace cannot contain five points of $Y$. Since $p\notin B$, it follows that $|B|+1\le4$, and hence $|B|\le3=3r$.
If \(r=2\), then $W_B$ is a three-dimensional subspace. By Lemma~\ref{lem:occupancy}, we have
$|X\cap W_B|
\le\frac52\dim W_B
=\frac{15}{2}$.
Since the number of points is an integer, we obtain $|X\cap W_B|\le7$. As $B\cup\{p\}\subseteq X\cap W_B$ and $p\notin B$, we have $|B|+1\le7$, so $|B|\le6=3r$.
If \(r=3\), then $B\subseteq Y\setminus\{p\}$. Writing $m=|Y|$ and recalling that $m\le10$, we obtain $|B|\le m-1\le9=3r$.
Thus, in every case,
$|B|
\le
3\dim\operatorname{span}
\{\pi(y):y\in B\}$
with $B\subseteq Y\setminus\{p\}$.
Therefore, the condition of Lemma~\ref{lem:partition} is satisfied.

Applying that lemma with $q=3$, we obtain a partition $Y\setminus\{p\}=G_1\cup G_2\cup G_3$ into pairwise disjoint subsets such that, for each $j=1,2,3$, the family $\{\pi(y):y\in G_j\}$ is linearly independent in $\mathbb R^4/\mathbb Rp$. Some of the subsets \(G_j\) may be empty.

For each \(j\), let $V_j=\operatorname{span}G_j$, where the span of an empty set is understood to be \(\{0\}\). We claim that \(p\notin V_j\).
If \(G_j\) is empty, then \(V_j=\{0\}\), and the assertion follows from \(p\ne0\). Otherwise, suppose \(p\in V_j\). Then there exist scalars \(c_y\), not all zero, such that $p=\sum_{y\in G_j}c_yy$. Applying \(\pi\) to both sides gives $0=\pi(p)=\sum_{y\in G_j}c_y\pi(y)$, which is a nontrivial linear dependence among the projected vectors indexed by \(G_j\). This contradicts their linear independence. Hence \(p\notin V_j\) for every \(j\).

Let \(\Pi_{V_j}\) be the orthogonal projection onto \(V_j\), and define $a_j=p-\Pi_{V_j}p$. Since \(p\notin V_j\), we have \(a_j\ne0\). By the defining property of orthogonal projection, $a_j\perp V_j$. Now define the linear form $\ell_j(x)=\langle a_j,x\rangle$ with $x\in\mathbb R^4$. For every \(y\in G_j\), we have \(y\in V_j\), and hence $\ell_j(y)=\langle a_j,y\rangle=0$. On the other hand, since \(p=\Pi_{V_j}p+a_j\) and \(a_j\perp V_j\), it means that
\[
\ell_j(p)
=\langle a_j,p\rangle=\langle a_j,\Pi_{V_j}p+a_j\rangle=\langle a_j,a_j\rangle=\|a_j\|^2>0.
\]
Thus \(\ell_j\) vanishes on \(G_j\) but does not vanish at \(p\). This construction also applies when \(G_j\) is empty, since then \(\Pi_{V_j}p=0\).

Consider the polynomial $F(x)=\ell_1(x)\ell_2(x)\ell_3(x)$. Each \(\ell_j\) is a homogeneous linear polynomial, so \(F\) is a homogeneous cubic polynomial.
If \(y\in Y\setminus\{p\}\), then \(y\in G_j\) for some \(j\in\{1,2,3\}\). Therefore, $\ell_j(y)=0$, and hence $F(y)=0$. However,
\[
F(p)
=\ell_1(p)\ell_2(p)\ell_3(p)
=\prod_{j=1}^3\|a_j\|^2>0.
\]
Therefore,
\[
\sum_{y\in Y}F(y)
=
F(p)+\sum_{y\in Y\setminus\{p\}}F(y)
=F(p)>0.
\]
This contradicts the vanishing cubic-moment identity established above, which requires $\sum_{y\in Y}F(y)=0$. The contradiction proves our claim: every \(p\in Y\) lies in a two-dimensional linear subspace containing at least five points of $Y$.

We next determine how these subspaces can intersect. By Lemma~\ref{lem:occupancy}, any two-dimensional subspace \(W\) satisfies $|X\cap W|\le\frac52\cdot2=5$. Since \(Y\subseteq X\), then every two-dimensional subspace containing at least five points of $Y$ therefore contains exactly five points of $Y$, and exactly five points of \(X\).
Let \(W_1\) and \(W_2\) be two distinct such subspaces. Since $\dim W_1=\dim W_2=2$, then their intersection has dimension either zero or one. 

We show that $W_1\cap W_2=\{0\}$.
Suppose instead that $\dim(W_1\cap W_2)=1$. Because $Y$ contains no two parallel points, it means that the one-dimensional subspace \(W_1\cap W_2\) contains at most one point of $Y$. Thus, 
$|Y \cap W_1 \cap W_2| \le 1$ with \(|Y \cap W_1|=|Y \cap W_2|=5\). Therefore, 
their union contains at least $5+5-1=9$ distinct points of $Y$.
On the other hand, by the dimension formula for sums of subspaces,
\[
\dim(W_1+W_2)
=\dim W_1+\dim W_2
  -\dim(W_1\cap W_2)
=2+2-1=3.
\]
Note that every point of $(Y\cap W_1)\cup(Y\cap W_2)$ lies in \(W_1+W_2\). Hence, this three-dimensional subspace contains at least $9$ points of \(X\). But Lemma~\ref{lem:occupancy} gives that
\[
|X\cap(W_1+W_2)|
\le\frac52\cdot3
=\frac{15}{2},
\]
so it can contain at most $7$ points of \(X\). This is a contradiction.

We conclude that any two distinct two-dimensional subspaces containing five points of $Y$ intersect only at the origin. Since every point of $Y$ has unit norm, it means that no point of $Y$ can belong to two distinct such subspaces. In particular, their five-point subsets of $Y$ are pairwise disjoint.

By the claim proved above, every point of $Y$ belongs to at least one such subspace. Choose one for each point of $Y$, and remove repeated choices. The resulting distinct subspaces cover $Y$, and their five-point subsets are pairwise disjoint. Therefore, $Y$ is a disjoint union of five-point sets. Thus $m=|Y|$ is a multiple of five.

Recall that \(m\) is even, because $Y$ was obtained from the ten points of \(X\) by deleting antipodal pairs, each consisting of two points. In the present case $Y$ is nonempty, so
$0<m\le10$,
$m\equiv0\pmod2$ and
$m\equiv0\pmod5$.
The only integer satisfying these conditions is $m=10$. Therefore \(Y=X\), and the ten points are partitioned into two disjoint five-point subsets lying in two distinct two-dimensional subspaces, say \(W_1\) and \(W_2\).

Finally, since \(W_1\) contains exactly five points of \(X\) and \(\dim W_1=2\), we have
\[
|X\cap W_1|=5
=\frac52\dim W_1.
\]
Thus equality holds in Lemma~\ref{lem:occupancy}. By the equality statement of that lemma, every point of \(X\) outside \(W_1\) is orthogonal to \(W_1\).
The five points of \(X\cap W_2\) all lie outside \(W_1\), because $W_1\cap W_2=\{0\}$ and all points have unit norm. Hence every point of \(X\cap W_2\) belongs to \(W_1^\perp\). Since these five points span \(W_2\) (they cannot all lie on one line, as $Y$ has no parallel pair), we get $W_2\subseteq W_1^\perp$. Both \(W_2\) and \(W_1^\perp\) have dimension two, so $W_2=W_1^\perp$. In particular, $W_1\perp W_2$.

Therefore, either $Y$ is empty, or \(Y=X\) and \(X\) consists of five points in each of two orthogonal two-dimensional subspaces.
\end{proof}

With the preceding lemmas, we now prove
Theorem~\ref{thm:classification}. For a linear map $L:U\to W$, let
$\ker L=\{u\in U:L(u)=0\}$ denote its \emph{kernel}.

\begin{proof}[Proof of Theorem~\ref{thm:classification}]
We first show that $X$ has distinct points.
Suppose that a unit vector $x$ occurs $h$ times in $X$.
By \eqref{eq:design}, $S(X)=\frac52I_4$ and $T(X)=0$.
Hence
\[
\begin{aligned}
\sum_{j=1}^{10}\ip{x}{x_j}^2
  (1+\ip{x}{x_j})
&=\sum_{j=1}^{10}\ip{x}{x_j}^2
  +\sum_{j=1}^{10}\ip{x}{x_j}^3\\
&=x^{\mathsf T}
  \left(\sum_{j=1}^{10}x_jx_j^{\mathsf T}\right)x
  +\left\langle
    \sum_{j=1}^{10}x_j^{\otimes3},
    x^{\otimes3}
   \right\rangle\\
&=x^{\mathsf T}S(X)x
  +\langle T(X),x^{\otimes3}\rangle\\
&=\frac52\|x\|^2
=\frac52.
\end{aligned}
\]
Since $-1\le\ip{x}{x_j}\le1$, it follows that every summand
is nonnegative. Moreover, 
$x_j=x$ contributes
$\ip{x}{x}^2(1+\ip{x}{x})=2$.
Thus $2h\le\frac52$, and hence $h\le\frac54$.
As $h$ is a positive integer, then $h=1$.
Hence all points of $X$ are distinct.

By Lemma~\ref{lem:delete}, there are two cases.
\begin{case}
    $Y=\varnothing$.
\end{case}

In this case,
$X=\{\pm v_1,\ldots,\pm v_5\}$,
where $\|v_i\|=1$.
Let $V=(v_1\ \cdots\ v_5)\in\R^{4\times5}$.
The second-moment condition gives
\[
\frac52I_4
=\sum_{i=1}^5
  \bigl(v_iv_i^{\mathsf T}
  +(-v_i)(-v_i)^{\mathsf T}\bigr)=2\sum_{i=1}^5v_iv_i^{\mathsf T}
=2VV^{\mathsf T}.
\]
Thus $VV^{\mathsf T}=\frac54I_4$,
which implies
$\operatorname{rank}V=4$ and
$\dim\ker V=5-4=1$.

Let $G=\frac45V^{\mathsf T}V$.
Then $G^{\mathsf T}=G$ and
$G^2=G$.
Furthermore, for every $a\in\R^5$,
$a^{\mathsf T}Ga=\frac45\|Va\|^2$,
so $\ker G=\ker V$.
Since $G$ is symmetric and idempotent,
it is the orthogonal projection onto
$(\ker V)^\perp$.
Choose a unit vector
$z=(z_1,\ldots,z_5)^{\mathsf T}$
spanning $\ker V$.
The orthogonal projection onto
$(\R z)^\perp$ is $I_5-zz^{\mathsf T}$.
Thus,
$G=I_5-zz^{\mathsf T}$ and
$V^{\mathsf T}V
=\frac54(I_5-zz^{\mathsf T})$.
Comparing diagonal entries and using
$\|v_i\|=1$, we obtain
$1=\frac54(1-z_i^2)$, and hence
$z_i^2=\frac15$.
So $z_i=\pm\frac{1}{\sqrt5}$ for every $i$.

Let
$\Delta=\operatorname{diag}(\varepsilon_1,\ldots,
\varepsilon_5)$, where
$\varepsilon_i\in\{1,-1\}$ is chosen so that
$\varepsilon_i z_i=\frac{1}{\sqrt5}$.
Replacing $V$ by $V\Delta$ does not change
$X=\{\pm v_1,\ldots,\pm v_5\}$.
Moreover,
$(V\Delta)(\Delta z)=Vz=0$ and
$\Delta z=\frac1{\sqrt5}\one$.
Thus, after changing the representative signs,
we may assume $z=\frac1{\sqrt5}\one$.
Let $\delta_{ij}$
equal to $1$ if $i=j$ and $0$ otherwise.
It follows that
\[
\ip{v_i}{v_j}
=(V^{\mathsf T}V)_{ij}=\frac54
  \left(\delta_{ij}-z_iz_j\right)=\frac54
  \left(\delta_{ij}-\frac15\right)=
\begin{cases}
1,&i=j,\\[1mm]
-\frac14,&i\ne j.
\end{cases}
\]
The vectors $u_1,\ldots,u_5$ satisfy
the same relations. Hence
$\ip{u_i}{u_j}=\ip{v_i}{v_j}$
with $1\le i,j\le5$.

Define
$L\left(\sum_{i=1}^5a_iu_i\right)
=\sum_{i=1}^5a_iv_i.$
To verify that $L$ is well defined,
suppose $\sum_i c_iu_i=0$.
By the equality of the Gram matrices,
\[
\begin{aligned}
\left\|\sum_i c_iv_i\right\|^2
&=\sum_{i,j}c_ic_j\ip{v_i}{v_j}\\
&=\sum_{i,j}c_ic_j\ip{u_i}{u_j}\\
&=\left\|\sum_i c_iu_i\right\|^2
=0.
\end{aligned}
\]
Thus $\sum_i c_iv_i=0$, so $L$ is
well defined and linear.
For $a=\sum_i a_iu_i$ and
$b=\sum_j b_ju_j$, we also have
\[
\ip{L(a)}{L(b)}
=\sum_{i,j}a_ib_j\ip{v_i}{v_j}=\sum_{i,j}a_ib_j\ip{u_i}{u_j}=\ip{a}{b}.
\]
Hence $L$ preserves inner products.
Since both families span $\R^4$, then
$L$ is an orthogonal transformation.
Hence,
$L(\pm u_i)=\pm v_i$ and
$L(A)=X$.
Therefore $X\cong A$.

\begin{case}
    $Y\ne\varnothing$.
\end{case} 

By Lemma~\ref{lem:delete}, $Y=X$, and
$X$ consists of five points in each of
two orthogonal two-dimensional subspaces
$W_1,W_2\subseteq\R^4$.
Thus
$\dim W_1=\dim W_2=2$,
$W_1\perp W_2$ and
$\R^4=W_1\oplus W_2$.
Choose orthonormal coordinates and relabel
the points so that
$x_i=(a_i,b_i,0,0)$ and
$x_{5+i}=(0,0,c_i,d_i)$ with $1\le i\le5$.
Since $\|x_i\|=\|x_{5+i}\|=1$,
we have $a_i^2+b_i^2=c_i^2+d_i^2=1$.

We first consider the five points in $W_1$.
By the first-moment condition, we have
$\sum_i a_i=\sum_i b_i=0$.
The upper-left $2\times2$ block of the
second-moment condition is
\[
\sum_{i=1}^5
\begin{pmatrix}
a_i^2&a_ib_i\\
a_ib_i&b_i^2
\end{pmatrix}
=\frac52I_2.
\]
Thus
$\sum_i a_i^2=\sum_i b_i^2=\frac52$
and
$\sum_i a_ib_i=0$.
Similarly, the third-moment condition gives that
\[
\sum_i a_i^3
=\sum_i a_i^2b_i
=\sum_i a_ib_i^2
=\sum_i b_i^3=0.
\]

Identify $W_1$ with $\mathbb C$ and let
$z_i=a_i+\mathrm i b_i$, where
$\mathrm i^2=-1$.
Since $a_i^2+b_i^2=1$, it follows that
$|z_i|=1$ for every $i$.
Using the moment identities, we have
\[
\begin{aligned}
\sum_i z_i
&=\sum_i a_i+\mathrm i\sum_i b_i
=0,\\
\sum_i z_i^2
&=\sum_i(a_i^2-b_i^2)
  +2\mathrm i\sum_i a_ib_i
=0,\\
\sum_i z_i^3
&=\sum_i(a_i^3-3a_ib_i^2)+\mathrm i
  \sum_i(3a_i^2b_i-b_i^3)
=0.
\end{aligned}
\]
Define $p_j=\sum_{i=1}^5z_i^j$.
Then
$p_1=p_2=p_3=0$.
For $1\le j\le5$, let
$e_j=
\sum_{1\le i_1<\cdots<i_j\le5}
z_{i_1}\cdots z_{i_j}$
be the $j$th elementary symmetric sum.
Thus,
$e_1=p_1=0$, $e_2=\sum_{i<j}z_iz_j$,
and $e_5=\prod_{i=1}^5z_i$.

Note that
\[
e_1p_1
=\left(\sum_i z_i\right)^2=\sum_i z_i^2+2\sum_{i<j}z_iz_j=p_2+2e_2.
\]
Hence $2e_2=e_1p_1-p_2=0$,
so $e_2=0$.
Next,
\[
e_2p_1
=\left(\sum_{i<j}z_iz_j\right)
  \left(\sum_kz_k\right)=3e_3+
  \sum_{i<j}(z_i^2z_j+z_iz_j^2),
\]
and
\[
e_1p_2
=\left(\sum_i z_i\right)
  \left(\sum_jz_j^2\right)=p_3+
  \sum_{i<j}(z_i^2z_j+z_iz_j^2).
\]
Then
$3e_3=e_2p_1-e_1p_2+p_3=0$,
and hence $e_3=0$.
Since $|z_i|=1$, we have
$z_i^{-1}=\overline{z_i}$, where
$\overline{z_i}=a_i-\mathrm i b_i$
denotes the complex conjugate of $z_i$.
Therefore,
\[
e_4
=\sum_{i=1}^5
  \prod_{\substack{j=1\\j\ne i}}^5z_j=e_5\sum_{i=1}^5z_i^{-1}
=e_5\sum_{i=1}^5\overline{z_i}
=e_5\overline{\sum_{i=1}^5z_i}
=e_5\overline{p_1}=0.
\]
Thus
$e_1=e_2=e_3=e_4=0$.
Hence
\[
\prod_{i=1}^5(t-z_i)
=t^5-e_1t^4+e_2t^3
  -e_3t^2+e_4t-e_5
=t^5-e_5.
\]
Since
$|e_5|=\prod_{i=1}^5|z_i|=1$,
we may write $e_5=e^{\mathrm i\theta}$
for some $\theta\in\R$.
Hence its five roots are
\[
t_j=
\exp\left(
\mathrm i\left(
\frac{\theta}{5}+\frac{2\pi j}{5}
\right)\right)~\text{for}~j=0,1,2,3,4.
\]
These roots are distinct, have modulus one,
and their successive arguments differ by
$\frac{2\pi}{5}$. Thus $z_1,\ldots,z_5$
are the vertices of a regular pentagon.

The same argument applies to the five points
in $W_2$, which therefore also form a
regular pentagon.
Since $W_1\perp W_2$, independent rotations
within the two planes combine into an
orthogonal transformation of $\R^4$,
carrying $X$, up to relabeling, onto $O$.
Hence $X\cong O$.

The two cases complete the proof.
\end{proof}

\section{Energy comparisons}
We first compute the pairwise inner products of
$A$, $P$, and $O$ to obtain the energy formulas
needed for the proof of Theorem~\ref{thm:counterexample}.

The unordered pair inner products of $A$ are
$-1,-\frac{1}{4},\frac{1}{4}$, with multiplicities $5,20,20$.
In $P$, two distinct two-element index sets
either meet in one index or are disjoint;
their inner products are $\frac{1}{6}$ and $-\frac{2}{3}$,
with multiplicities $30$ and $15$.
In $O$, the $25$ cross-plane pairs have
inner product zero. The ten edges of the
two pentagons have inner product
$\frac{-1+\sqrt5}{4}$, and the ten diagonals
have inner product $\frac{-1-\sqrt5}{4}$.

Then, for $k\ge1$, we have
$a_k=20\left[\left(\frac54\right)^k+\left(\frac34\right)^k\right]$,
$p_k=30\left(\frac76\right)^k+15\left(\frac13\right)^k$ and
 $o_k=25+10\left[\left(\frac{3+\sqrt5}{4}\right)^k+\left(\frac{3-\sqrt5}{4}\right)^k\right]$. Thus
$M_3(A)=M_3(O)=\frac{95}{2}$ and
$M_3(P)=\frac{1735}{36}
=\frac{95}{2}+\frac{25}{36}$.

\begin{lemma}\label{lem:allk}
For every integer $k\ge14$, $o_k>a_k>p_k$.
\end{lemma}
\begin{proof}
We first verify the inequalities for $k=14$.
Let $\alpha=\frac{3+\sqrt5}{4}$,
$\beta=\frac{3-\sqrt5}{4}$, and
$T_j=(2\alpha)^j+(2\beta)^j$.
Since
$2\alpha+2\beta=3$ and
$(2\alpha)(2\beta)=1$, then
the numbers $2\alpha$ and $2\beta$
satisfy $t^2-3t+1=0$.
Hence
$T_0=2$, $T_1=3$ and
$T_j=3T_{j-1}-T_{j-2}$.
This recurrence gives $T_7=843$.
Since $(2\alpha)(2\beta)=1$, it means that
$$T_{14}
=T_7^2-2(2\alpha\cdot2\beta)^7
=843^2-2=710647.$$

Using the formulas for $a_k,p_k,o_k$,
we obtain
\[
\begin{aligned}
a_{14}
&=\frac{20(5^{14}+3^{14})}{4^{14}}
 =\frac{15270746485}{33554432},\\
o_{14}
&=25+\frac{10\cdot710647}{2^{14}}
 =\frac{3758035}{8192},\\
p_{14}
&=\frac{30\cdot7^{14}+15\cdot2^{14}}{6^{14}}
 =\frac{1130371801735}{4353564672}.
\end{aligned}
\]
Thus,
\[
\begin{aligned}
o_{14}-a_{14}
&=\frac{122164875}{33554432}>0,\\
a_{14}-p_{14}
&=\frac{3485497882828325}
        {17832200896512}>0.
\end{aligned}
\]
Therefore $o_{14}>a_{14}>p_{14}$.

We now prove the inequalities for all \(k\ge14\)
by induction.

First, we prove \(o_k>a_k\). Let
\(p=\frac{5}{4}\), \(q=\frac{3}{4}\), and \(D_k=o_k-a_k\).
Recall that
\(a_k=20(p^k+q^k)\) and \(o_k=25+10(\alpha^k+\beta^k)\),
where
\(\alpha=\frac{3+\sqrt5}{4}\) and
\(\beta=\frac{3-\sqrt5}{4}\).
Thus
\(D_k=25+10\alpha^k+10\beta^k-20p^k-20q^k\), and hence
\[
\begin{aligned}
D_{k+1}-pD_k
&=25+10\alpha^{k+1}+10\beta^{k+1}
  -20p^{k+1}-20q^{k+1}-p(25+10\alpha^k+10\beta^k
  -20p^k-20q^k)\\
&=25(1-p)
  +10(\alpha-p)\alpha^k+10(\beta-p)\beta^k
  +20(p-q)q^k\\
&=10(\alpha-p)\alpha^k
  -10(p-\beta)\beta^k-\frac{25}{4}+10q^k,
\end{aligned}
\]
where we used \(1-p=-\frac{1}{4}\) and
\(p-q=\frac{1}{2}\).

Since \(\sqrt5>\frac{11}{5}\), we have
\(\alpha-p
=\frac{3+\sqrt5}{4}-\frac{5}{4}
=\frac{\sqrt5-2}{4}
>\frac{1}{20}\).
So \(\alpha>p=\frac{5}{4}>1\).
Hence, for \(k\ge14\),
\(\alpha^k>
\left(\frac{5}{4}\right)^k
\ge\left(\frac{5}{4}\right)^{14}>20\) by
\(5^{14}=6103515625
>20\cdot4^{14}=5368709120\).
Thus,
\(10(\alpha-p)\alpha^k
>10\cdot\frac{1}{20}\cdot20=10\).

On the other hand, since \(2<\sqrt5<3\), we have
\(0<\beta=\frac{3-\sqrt5}{4}<\frac{1}{4}\).
Moreover \(0<\beta<p=\frac{5}{4}\), we have
\(0<p-\beta<\frac{5}{4}\). Therefore,
for \(k\ge14\),
\[
0<10(p-\beta)\beta^k
<10\cdot\frac{5}{4}
  \left(\frac{1}{4}\right)^k
\le\frac{25}{2}4^{-14}<1.
\]
Also, \(q=\frac{3}{4}>0\), so \(10q^k>0\).

Combining these estimates, we have
\[
\begin{aligned}
D_{k+1}-pD_k
&=10(\alpha-p)\alpha^k
  -10(p-\beta)\beta^k-\frac{25}{4}+10q^k\\
&>10-1-\frac{25}{4}\\
&=\frac{11}{4}>0.
\end{aligned}
\]
Thus
\(D_{k+1}>pD_k=\frac{5}{4}D_k\)
for \(k\ge14\).
The base-case calculation above gives
\(D_{14}=o_{14}-a_{14}>0\).
If \(D_k>0\) for some \(k\ge14\), then
\(D_{k+1}>\frac{5}{4}D_k>0\).
By induction, \(D_k>0\) for all \(k\ge14\),
that is,
\(o_k>a_k\) for \(k\ge14\).

We next prove \(a_k>p_k\).
Recall that
\(a_k=20\left[
\left(\frac{5}{4}\right)^k+
\left(\frac{3}{4}\right)^k\right]\)
and
\(p_k=30\left(\frac{7}{6}\right)^k
+15\left(\frac{1}{3}\right)^k\).
Note that
\[
\begin{aligned}
a_{k+1}-\frac{7}{6}a_k
&=20\left[
\left(\frac{5}{4}\right)^{k+1}
+\left(\frac{3}{4}\right)^{k+1}\right]-\frac{70}{3}\left[
\left(\frac{5}{4}\right)^k
+\left(\frac{3}{4}\right)^k\right]\\
&=20\left[
\left(\frac{5}{4}-\frac{7}{6}\right)
\left(\frac{5}{4}\right)^k
+\left(\frac{3}{4}-\frac{7}{6}\right)
\left(\frac{3}{4}\right)^k\right]\\
&=\frac{5}{3}\left(\frac{3}{4}\right)^k
\left[\left(\frac{5}{3}\right)^k-5\right].
\end{aligned}
\]
Since
\(\left(\frac{5}{3}\right)^4
=\frac{625}{81}>5\)
and \(\frac{5}{3}>1\), we have
\(\left(\frac{5}{3}\right)^k>5\) for every \(k\ge4\).
Hence
\(a_{k+1}-\frac{7}{6}a_k>0\)
for \(k\ge4\).
For \(p_k\), we know that
\[
\begin{aligned}
p_{k+1}-\frac{7}{6}p_k
&=30\left(\frac{7}{6}\right)^{k+1}
  +15\left(\frac{1}{3}\right)^{k+1}-\frac{7}{6}\left[
  30\left(\frac{7}{6}\right)^k
  +15\left(\frac{1}{3}\right)^k\right]\\
&=30\left(\frac{7}{6}\right)^k
  \left(\frac{7}{6}-\frac{7}{6}\right)+15\left(\frac{1}{3}\right)^k
  \left(\frac{1}{3}-\frac{7}{6}\right)\\
&=-\frac{25}{2}\left(\frac{1}{3}\right)^k<0.
\end{aligned}
\]
Now let \(C_k=a_k-p_k\). Subtracting
the two preceding differences, we get
\[
\begin{aligned}
C_{k+1}-\frac{7}{6}C_k
&=(a_{k+1}-p_{k+1})
  -\frac{7}{6}(a_k-p_k)\\
&=\left(a_{k+1}-\frac{7}{6}a_k\right)
  -\left(p_{k+1}-\frac{7}{6}p_k\right)\\
&>0
\end{aligned}
\] for $k\ge14$.
Therefore,
\(C_{k+1}>\frac{7}{6}C_k\)
for \(k\ge14\).

The base-case calculation above gives
\(C_{14}=a_{14}-p_{14}>0\).
If \(C_k>0\) for some \(k\ge14\), then
\(C_{k+1}>\frac{7}{6}C_k>0\).
By induction, \(C_k>0\) for every
\(k\ge14\), so
\(a_k>p_k\) for \(k\ge14\).

Therefore, $o_k>a_k>p_k$ for \(k\ge14\).
\end{proof}

\begin{proof}[Proof of Theorem~\ref{thm:counterexample}]
Let
\(E_{k,\lambda}(X)=M_3(X)+\lambda M_k(X)\).
Recall that
\(M_k(A)=a_k\), \(M_k(P)=p_k\),
and \(M_k(O)=o_k\).
Note that
\(M_3(A)=M_3(O)=\frac{95}{2}\) and
\(M_3(P)=\frac{95}{2}+\frac{25}{36}\).

We first compare the energies of $P$ and $A$.
Using \(C_k=a_k-p_k\), we obtain
\[
\begin{aligned}
E_{k,\lambda}(P)-E_{k,\lambda}(A)
&=\bigl(M_3(P)+\lambda M_k(P)\bigr)-\bigl(M_3(A)+\lambda M_k(A)\bigr)\\
&=\bigl(M_3(P)-M_3(A)\bigr)+\lambda\bigl(M_k(P)-M_k(A)\bigr)\\
&=\frac{25}{36}+\lambda(p_k-a_k)\\
&=\frac{25}{36}-\lambda C_k.
\end{aligned}
\]
By Lemma~\ref{lem:allk}, \(a_k>p_k\)
for every integer \(k\ge14\), so
\(C_k=a_k-p_k>0\).
Since
\(0<\lambda<\frac{25}{36C_k}\) and \(C_k>0\), 
it follows that \(\lambda C_k<\frac{25}{36}\).
Thus,
\(E_{k,\lambda}(P)-E_{k,\lambda}(A)
=\frac{25}{36}-\lambda C_k>0\),
and hence \(E_{k,\lambda}(A)<E_{k,\lambda}(P)\).

Next, we compare $O$ and $A$.
Since \(M_3(O)=M_3(A)=\frac{95}{2}\), we have
\[
\begin{aligned}
E_{k,\lambda}(O)-E_{k,\lambda}(A)
&=\bigl(M_3(O)-M_3(A)\bigr)+\lambda\bigl(M_k(O)-M_k(A)\bigr)\\
&=\lambda(o_k-a_k).
\end{aligned}
\]
Lemma~\ref{lem:allk} gives \(o_k>a_k\)
for \(k\ge14\). Since \(\lambda>0\),
it implies that
\(E_{k,\lambda}(O)-E_{k,\lambda}(A)
=\lambda(o_k-a_k)>0\).
Therefore,
\(E_{k,\lambda}(A)<\min\{E_{k,\lambda}(P),E_{k,\lambda}(O)\}\).

It remains to verify that the potential
\(f_{k,\lambda}(r)=(2-\frac{r}{2})^3+\lambda(2-\frac{r}{2})^k\)
is completely monotonic.

For any integer \(m\ge0\), let
\(g_m(r)=(2-\frac{r}{2})^m\).
We have
\(g_m'(r)=-\frac{m}{2}(2-\frac{r}{2})^{m-1}\)
and, for \(m\ge2\),
\(g_m''(r)=\frac{m(m-1)}{2^2}(2-\frac{r}{2})^{m-2}\).
More generally, repeated differentiation
gives, for \(0\le j\le m\),
\[
\begin{aligned}
g_m^{(j)}(r)
&=\left(-\frac12\right)^j
  m(m-1)\cdots(m-j+1)\times(2-\frac{r}{2})^{m-j}\\
&=(-1)^j\frac{m!}{2^j(m-j)!}
  (2-\frac{r}{2})^{m-j}.
\end{aligned}
\]
Since \(2-\frac{r}{2}\ge0\) and
\(\frac{m!}{2^j(m-j)!}>0\), it means that
$$(-1)^jg_m^{(j)}(r)=\frac{m!}{2^j(m-j)!}(2-\frac{r}{2})^{m-j}\ge0$$
for \(0<r\le4\) and \(0\le j\le m\).
When \(j=m\), the exponent-zero factor
is interpreted as $1$.
For \(j>m\), we have \(g_m^{(j)}(r)=0\).
Thus
\((-1)^jg_m^{(j)}(r)\ge0\)
for \(j\ge0\) and \(0<r<4\).

Applying this result with \(m=3\) and \(m=k\),
and using \(\lambda>0\), we obtain
\[
(-1)^jf_{k,\lambda}^{(j)}(r)
=(-1)^jg_3^{(j)}(r)
  +\lambda(-1)^jg_k^{(j)}(r)\ge0
\]
for every integer \(j\ge0\) and
\(0<r<4\), with the corresponding
one-sided endpoint values at \(r=4\).
Since \(f_{k,\lambda}\) is smooth
on \((0,4)\), then it is completely monotonic.

Finally, for unit vectors \(x,y\),
we have \(\|x-y\|^2=2-2\ip{x}{y}\),
and hence
\(2-\frac{\|x-y\|^2}{2}=1+\ip{x}{y}\).
Therefore, for each of the three
distinct-point configurations \(X=A,P,O\),
\[
\begin{aligned}
E_{f_{k,\lambda}}(X)
&=\sum_{i<j}
  f_{k,\lambda}(\|x_i-x_j\|^2)\\
&=\sum_{i<j}
  \left[
  (1+\ip{x_i}{x_j})^3
  +\lambda(1+\ip{x_i}{x_j})^k
  \right]\\
&=M_3(X)+\lambda M_k(X)\\
&=E_{k,\lambda}(X).
\end{aligned}
\]
Thus
\(E_{f_{k,\lambda}}(A)<\min\{E_{f_{k,\lambda}}(P),E_{f_{k,\lambda}}(O)\}\).
Since \(f_{k,\lambda}\) is completely
monotonic and \(A\) is an admissible
ten-point spherical code, neither
$P$ nor $O$ minimizes its energy
among all ten-point codes on \(S^3\).
This disproves
Conjecture~\ref{con-1}.
\end{proof}

In particular, when $k=14$, the choice $\lambda=\frac{1}{1000}$ lies in the stated interval and provides an explicit counterexample to Conjecture~\ref{con-1}.

\section{Rigidity and the global minimizing phase}
For $X\in\mathcal M$, let
$s=\sum_i x_i$, $S=\sum_i x_ix_i^{\mathsf T}$,
$T=\sum_i x_i^{\otimes3}$ and $D(X)=M_3(X)-\frac{95}{2}$.
The norms on matrices and tensors below are Euclidean entry norms.

\begin{lemma}\label{lem:defect}
For every $X\in\mathcal M$, we have
\begin{equation}\label{eq:defect}
 D(X)=\frac32\|s\|^2+\frac32\left\|S-\frac52I_4\right\|_F^2
                         +\frac12\|T\|^2.
\end{equation}
Thus $D\ge0$, and its zero set consists exactly of the
orthogonal and relabeling orbits of $A$ and $O$.
\end{lemma}
\begin{proof}
Fix \(X=(x_1,\ldots,x_{10})\in\mathcal M\)
and let \(t_{ij}=\ip{x_i}{x_j}\).
By the bilinearity of the inner product,
\[
\sum_{i,j}t_{ij}
=\sum_{i,j}\ip{x_i}{x_j}
=\left\langle\sum_i x_i,\sum_jx_j\right\rangle
=\|s\|^2.
\]
For the second powers, using
\(\tr(uv^{\mathsf T})=\ip{u}{v}\)
and the cyclic property of the trace,
we obtain
\[
\begin{aligned}
\sum_{i,j}t_{ij}^2
&=\sum_{i,j}\ip{x_i}{x_j}^2\\
&=\sum_{i,j}
  \tr(x_ix_i^{\mathsf T}x_jx_j^{\mathsf T})\\
&=\tr\left(
  \sum_{i,j}
  x_ix_i^{\mathsf T}x_jx_j^{\mathsf T}
  \right)\\
&=\tr\left(
  \left(\sum_i x_ix_i^{\mathsf T}\right)^2
  \right)\\
&=\tr(S^2).
\end{aligned}
\]
For the third powers, write
\(x_i=(x_{i1},\ldots,x_{i4})^{\mathsf T}\).
Since
\(T_{abc}=\sum_{i=1}^{10}x_{ia}x_{ib}x_{ic}\)
for \(1\le a,b,c\le4\),
the tensor norm satisfies
\[
\begin{aligned}
\|T\|^2
&=\sum_{a,b,c=1}^4 T_{abc}^2\\
&=\sum_{a,b,c=1}^4
  \left(\sum_i x_{ia}x_{ib}x_{ic}\right)
  \left(\sum_j x_{ja}x_{jb}x_{jc}\right)\\
&=\sum_{i,j}
  \sum_{a,b,c=1}^4
  x_{ia}x_{ja}x_{ib}x_{jb}x_{ic}x_{jc}\\
&=\sum_{i,j}
  \left(\sum_a x_{ia}x_{ja}\right)
  \left(\sum_b x_{ib}x_{jb}\right)
  \left(\sum_c x_{ic}x_{jc}\right)\\
&=\sum_{i,j}\ip{x_i}{x_j}^3\\
&=\sum_{i,j}t_{ij}^3.
\end{aligned}
\]
Thus \(\sum_{i,j}t_{ij}=\|s\|^2\), 
\(\sum_{i,j}t_{ij}^2=\tr(S^2)\), and 
\(\sum_{i,j}t_{ij}^3=\|T\|^2\).

We now calculate \(M_3(X)\).
Since each $x_i$ is a unit vector, then
\(t_{ii}=\ip{x_i}{x_i}=1\), and hence
\((1+t_{ii})^3=8\).
There are ten diagonal terms,
whose total contribution is \(80\).

Moreover, \(t_{ij}=t_{ji}\), so every
unordered pair with \(i<j\) appears
twice in the sum over ordered pairs
with \(i\ne j\). Therefore,
\[
\sum_{i,j}(1+t_{ij})^3
=\sum_{i\ne j}(1+t_{ij})^3
  +\sum_i(1+t_{ii})^3
=2M_3(X)+80.
\]
Since \((1+t_{ij})^3
=1+3t_{ij}+3t_{ij}^2+t_{ij}^3\),
we obtain
\[
\begin{aligned}
2M_3(X)
&=\sum_{i,j}(1+t_{ij})^3-80\\
&=\sum_{i,j}
  (1+3t_{ij}+3t_{ij}^2+t_{ij}^3)-80\\
&=100+3\sum_{i,j}t_{ij}
  +3\sum_{i,j}t_{ij}^2
  +\sum_{i,j}t_{ij}^3-80\\
&=20+3\|s\|^2
  +3\tr(S^2)+\|T\|^2.
\end{aligned}
\]
Since \(\|x_i\|=1\) for all \(i\), it means that
\[
\tr S
=\tr\left(\sum_i x_ix_i^{\mathsf T}\right)
=\sum_i\tr(x_ix_i^{\mathsf T})
=\sum_i\|x_i\|^2=10.
\]
As $S$ is symmetric, we have
\[
\begin{aligned}
\left\|S-\frac{5}{2}I_4\right\|_F^2
&=\tr\left(
  \left(S-\frac{5}{2}I_4\right)^2\right)\\
&=\tr\left(S^2-5S+\frac{25}{4}I_4\right)\\
&=\tr(S^2)-5\tr S
  +\frac{25}{4}\tr I_4\\
&=\tr(S^2)-50+25\\
&=\tr(S^2)-25,
\end{aligned}
\]
where \(\tr I_4=4\).
Thus,
\[
\tr(S^2)
=\left\|S-\frac{5}{2}I_4\right\|_F^2+25.
\]

Therefore,
\[
\begin{aligned}
2M_3(X)
&=20+3\|s\|^2
  +3\left(
    \left\|S-\frac{5}{2}I_4\right\|_F^2+25
   \right)
  +\|T\|^2\\
&=95+3\|s\|^2
  +3\left\|S-\frac{5}{2}I_4\right\|_F^2
  +\|T\|^2.
\end{aligned}
\]
Since \(D(X)=M_3(X)-\frac{95}{2}\), it follows that
\[
D(X)
=\frac{3}{2}\|s\|^2
+\frac{3}{2}\left\|S-\frac{5}{2}I_4\right\|_F^2
+\frac{1}{2}\|T\|^2,
\]
proving \eqref{eq:defect}.

Each term on the right is nonnegative,
and all three coefficients are positive.
Hence \(D(X)\ge0\). 
We have \(D(X)=0\) if and only if \(s=0\), \(S=\frac{5}{2}I_4\), and \(T=0\), which is equivalent to \(X\) satisfying \eqref{eq:design}.
By Theorem~\ref{thm:classification},
such a tuple has distinct points and
is congruent to $A$ or $O$.

Now, we verify that both $A$
and $O$ satisfy \eqref{eq:design}.
For \(A=\{\pm u_1,\ldots,\pm u_5\}\),
the antipodal pairs give 
\(\sum_{x\in A}x=\sum_{i=1}^5(u_i-u_i)=0\)
and
\[
\sum_{x\in A}x^{\otimes3}
=\sum_{i=1}^5
\left(u_i^{\otimes3}
+(-u_i)^{\otimes3}\right)=0.
\]
Furthermore, using
\(\sum_{i=1}^5u_iu_i^{\mathsf T}=\frac{5}{4}I_4\), we obtain
\[
\sum_{x\in A}xx^{\mathsf T}
=\sum_{i=1}^5
  \left(u_iu_i^{\mathsf T}
  +(-u_i)(-u_i)^{\mathsf T}\right)
=2\sum_{i=1}^5u_iu_i^{\mathsf T}
=\frac{5}{2}I_4.
\]
Thus $A$ satisfies all three
moment identities.

For $O$, consider first a regular
pentagon in a two-dimensional plane.
Let \(\omega=e^{2\pi\mathrm i/5}\) and
write its vertices as
\(z_j=\omega^j=a_j+\mathrm i b_j\),
where \(j=0,\ldots,4\).
Since \(\omega^5=1\) and
\(\omega^m\ne1\) for \(m=1,2,3\),
then
\[
\sum_{j=0}^4z_j^m
=\sum_{j=0}^4\omega^{mj}
=\frac{1-\omega^{5m}}{1-\omega^m}
=0.
\]
Taking real and imaginary parts
for \(m=1\), we obtain
\(\sum_j a_j=\sum_j b_j=0\),
which gives the first moment.
Since \(|z_j|=1\), we have
\(a_j^2+b_j^2=1\). Also,
$z_j^2=(a_j^2-b_j^2)+2\mathrm i a_jb_j$.
Using \(\sum_jz_j^2=0\), we get
$\sum_j(a_j^2-b_j^2)=0$ and
$\sum_j a_jb_j=0$.
Since \(\sum_j(a_j^2+b_j^2)=5\), it means that
$\sum_j a_j^2=\sum_j b_j^2=\frac{5}{2}$ and
$\sum_j a_jb_j=0$.
Thus the second moment of this
pentagon is \(\frac{5}{2}I_2\).
For the third moment, since
\[
\begin{aligned}
4a_j^3
&=3a_j+\operatorname{Re}(z_j^3),\\
4a_j^2b_j
&=b_j+\operatorname{Im}(z_j^3),\\
4a_jb_j^2
&=a_j-\operatorname{Re}(z_j^3),\\
4b_j^3
&=3b_j-\operatorname{Im}(z_j^3),
\end{aligned}
\]
we have \(a_j^2+b_j^2=1\)
and 
\[
z_j^3=(a_j^3-3a_jb_j^2)
+\mathrm i(3a_j^2b_j-b_j^3).
\]
Since \(\sum_jz_j=\sum_jz_j^3=0\),
it follows that
\[
\sum_j a_j^3
=\sum_j a_j^2b_j
=\sum_j a_jb_j^2
=\sum_j b_j^3=0.
\]
Hence the third-moment tensor
of this pentagon is zero.

The same calculations apply to
the other regular pentagon in $O$.
Since the two pentagons lie in
orthogonal two-dimensional coordinate
planes, their first and third moments
combine to give zero in \(\mathbb R^4\),
while their second moments give
\[
S(O)=
\begin{pmatrix}
\frac{5}{2}I_2&0\\
0&\frac{5}{2}I_2
\end{pmatrix}
=\frac{5}{2}I_4.
\]
All mixed third-moment coordinates
also vanish, since each point of $O$
lies entirely in one of the two planes.
Therefore $O$ satisfies
\eqref{eq:design}.

We conclude that \(D(A)=D(O)=0\).
Since the moment identities and $D$
are invariant under orthogonal
transformations and relabeling,
all tuples congruent to $A$ or $O$
also satisfy \(D(X)=0\).
By Theorem \ref{thm:classification}, this proves that these
are precisely the zeros of $D$.
\end{proof}

Let $\OA$ be the union of the orthogonal orbits of all labelings of
$A$, a compact subset of the ambient Euclidean space $(\R^4)^{10}$.
An orbit here is the set obtained by applying one orthogonal map
simultaneously to all points of a fixed labeled tuple.
Writing $A=(\xi_1,\ldots,\xi_{10})$ in any fixed order, the distance is
\[
 d(X,\OA)=\min_{\substack{Q\in\mathrm O(4)\\\pi\in\mathfrak S_{10}}}
       \left(\sum_{i=1}^{10}\|x_i-Q\xi_{\pi(i)}\|^2\right)^{1/2},
\]
where $\mathfrak S_{10}$ is the set of all permutations of
$\{1,\ldots,10\}$. Compactness follows from compactness of
$\mathrm O(4)$ and the finite number of labelings.
The tangent vectors to $\mathcal M$ at $X$ are tuples $(v_i)$ with
$\ip{x_i}{v_i}=0$ for every $i$. The differential of a moment
map is its first-order variation along such velocities.
An infinitesimal rotation is a velocity tuple $(Kx_i)$ generated by
a skew-symmetric matrix $K$, that is, $K^{\mathsf T}=-K$.
For a $C^2$ function, the first two derivatives are continuous, including
their one-sided endpoint limits on a closed interval.

\begin{lemma}\label{lem:rigidity}
There are an open neighborhood $U$ of $\OA$ in $\mathcal M$
and $c>0$ such
that
\[
 D(X)\ge c\,d(X,\OA)^2\qquad\text{for every }X\in U.
\]
For every $\phi\in C^2([-1,1])$, if
$H_\phi(X)=\sum_{i<j}\phi(\ip{x_i}{x_j})$, there is also $C\ge0$
such that
\[
 |H_\phi(X)-H_\phi(A)|\le C\,d(X,\OA)^2 \qquad\text{for every }X\in U.
\]
\end{lemma}
\begin{proof}

We first determine the common kernel of the
differentials of the three moment defects
in \eqref{eq:defect} at \(A\).

Write \(A=\{\pm u_1,\ldots,\pm u_5\}\).
For each antipodal pair \(u_i,-u_i\),
let \(v_i^+,v_i^-\) be the corresponding
tangent velocities. Since these velocities
are tangent to \(S^3\),
\(\ip{u_i}{v_i^+}=\ip{u_i}{v_i^-}=0\).
Let
\(w_i=\frac{v_i^++v_i^-}{2}\) and
\(z_i=\frac{v_i^+-v_i^-}{2}\).
Then
\(v_i^+=w_i+z_i\),
\(v_i^-=w_i-z_i\), and
\(w_i,z_i\perp u_i\).

The first-moment differential is
\[
\begin{aligned}
ds_A(v)
&=\sum_{i=1}^5(v_i^++v_i^-)\\
&=\sum_{i=1}^5
  \bigl((w_i+z_i)+(w_i-z_i)\bigr)\\
&=2\sum_{i=1}^5w_i.
\end{aligned}
\]
For the second moment, using
\(\left.\frac{d}{dt}\bigl(x(t)x(t)^{\mathsf T}\bigr)\right|_{t=0}=x'(0)x(0)^{\mathsf T}+x(0)x'(0)^{\mathsf T}\),
we obtain
\[
\begin{aligned}
dS_A(v)
&=\sum_{i=1}^5
  \bigl(
  v_i^+u_i^{\mathsf T}
  +u_i(v_i^+)^{\mathsf T}
  -v_i^-u_i^{\mathsf T}
  -u_i(v_i^-)^{\mathsf T}
  \bigr)\\
&=\sum_{i=1}^5
  \bigl(
  (v_i^+-v_i^-)u_i^{\mathsf T}
  +u_i(v_i^+-v_i^-)^{\mathsf T}
  \bigr)\\
&=2\sum_{i=1}^5
  (z_iu_i^{\mathsf T}
   +u_iz_i^{\mathsf T}).
\end{aligned}
\]

Let \(U_0,Z\in\R^{4\times5}\) have columns
\(u_i,z_i\), respectively. Then
\(dS_A(v)=2(U_0Z^{\mathsf T}+ZU_0^{\mathsf T})\).
The regular simplex identities are
\(U_0U_0^{\mathsf T}=\frac{5}{4}I_4\),
\(U_0^{\mathsf T}U_0=\frac{5}{4}\left(I_5-\frac{1}{5}\one\one^{\mathsf T}\right)\),
and \(U_0\one=0\).
Hence
\(I_5=\frac{4}{5}U_0^{\mathsf T}U_0+\frac{1}{5}\one\one^{\mathsf T}\).
Then
\[
Z
=ZI_5
=\frac{4}{5}ZU_0^{\mathsf T}U_0
  +\frac{1}{5}Z\one\one^{\mathsf T}
=KU_0+b\one^{\mathsf T},
\]
where
\(K=\frac{4}{5}ZU_0^{\mathsf T}\) and
\(b=\frac{1}{5}Z\one\).
Thus, \(z_i=Ku_i+b\).

Using \(U_0\one=0\), we have
\[
ZU_0^{\mathsf T}
=(KU_0+b\one^{\mathsf T})U_0^{\mathsf T}
=K(U_0U_0^{\mathsf T})
  +b(U_0\one)^{\mathsf T}
=\frac{5}{4}K.
\]
Taking transposes yields
\(U_0Z^{\mathsf T}=\frac{5}{4}K^{\mathsf T}\),
and hence 
\[
dS_A(v)
=2(U_0Z^{\mathsf T}
    +ZU_0^{\mathsf T})
=2\left(
   \frac{5}{4}K^{\mathsf T}
   +\frac{5}{4}K\right)
=\frac{5}{2}(K+K^{\mathsf T}).
\]
Thus \(dS_A(v)=0\) implies that \(K^{\mathsf T}=-K\).

Since \(z_i\perp u_i\) and \(z_i=Ku_i+b\), it follows that
$0
=\ip{u_i}{z_i}
=\ip{u_i}{Ku_i}+\ip{u_i}{b}
=\ip{u_i}{b}$,
where
\(\ip{u_i}{Ku_i}=u_i^{\mathsf T}Ku_i=0\)
because \(K^{\mathsf T}=-K\).
As \(u_1,\ldots,u_5\) span \(\R^4\),
we obtain \(b=0\). Therefore,
\(z_i=Ku_i\) and \(K^{\mathsf T}=-K\).

We next determine the remaining
velocities \(w_i\) from the
third-moment differential.

We work within the four-dimensional subspace
\[
H=\left\{
y\in\R^5:\sum_{i=1}^5y_i=0
\right\},
\]
identifying it isometrically with \(\R^4\).
Recall that
\(u_i=\sqrt{\frac{5}{4}}\left(e_i-\frac{1}{5}\one\right)\).
Since \(w_i\in H\),
\(\ip{w_i}{\one}=\sum_{j=1}^5(w_i)_j=0\).
Since \(w_i\perp u_i\), we have
$$0
=\ip{w_i}{u_i}
=\sqrt{\frac{5}{4}}
  \left(
  \ip{w_i}{e_i}
  -\frac{1}{5}\ip{w_i}{\one}
  \right)
=\sqrt{\frac{5}{4}}(w_i)_i.$$
Hence \((w_i)_i=0\) for every \(i\).

For any differentiable curve \(x(t)\)
and fixed \(y\in H\), we have
\(\left.\frac{d}{dt}\ip{x(t)}{y}^3\right|_{t=0}=3\ip{x(0)}{y}^2\ip{x'(0)}{y}\).
Applying this identity to the two
points of each antipodal pair gives
\[
\begin{aligned}
\ip{dT_A(v)}{y^{\otimes3}}
&=3\sum_{i=1}^5
  \bigl(
  \ip{u_i}{y}^2\ip{v_i^+}{y}
  +\ip{-u_i}{y}^2\ip{v_i^-}{y}
  \bigr)\\
&=3\sum_{i=1}^5
  \ip{u_i}{y}^2
  \ip{v_i^++v_i^-}{y}\\
&=6\sum_{i=1}^5
  \ip{u_i}{y}^2\ip{w_i}{y}.
\end{aligned}
\]
Since \(y\in H\), it follows that
\[
\ip{u_i}{y}
=\sqrt{\frac{5}{4}}
  \left(y_i-\frac{1}{5}\sum_{j=1}^5y_j\right)
=\sqrt{\frac{5}{4}}\,y_i.
\]
Therefore,
\[
\ip{dT_A(v)}{y^{\otimes3}}
=6\sum_{i=1}^5
  \frac{5}{4}y_i^2\ip{w_i}{y}
=\frac{15}{2}
  \sum_{i=1}^5y_i^2\ip{w_i}{y}.
\]

Suppose that \(dT_A(v)=0\), and define
\(F(y)=\sum_{i=1}^5y_i^2\ip{w_i}{y}\) and
\(L(y)=\sum_{i=1}^5y_i\).
Then \(F\) is a homogeneous cubic
polynomial on \(\R^5\), and
\(F(y)=0\) whenever \(L(y)=0\).

To express this vanishing condition
as a polynomial identity, let
\(t=L(y)\), so
\(y_5=t-\sum_{i=1}^4y_i\).
Consider
\[
\widetilde F(t,y_1,\ldots,y_4)
=
F\left(
y_1,\ldots,y_4,
t-\sum_{i=1}^4y_i
\right).
\]
Since \(F\) vanishes on \(H=\{L=0\}\), it means that
\(\widetilde F(0,y_1,\ldots,y_4)=0\)
for all \(y_1,\ldots,y_4\).
Thus the constant coefficient of
\(\widetilde F\) as a polynomial in \(t\)
is zero, so \(\widetilde F\) is
divisible by \(t\). Returning to the
original coordinates, we obtain
\(F(y)=L(y)Q(y)\),
where \(Q\) is a homogeneous quadratic
polynomial.

Write
\[
Q(y)=\sum_{i=1}^5q_{ii}y_i^2
+\sum_{1\le i<j\le5}q_{ij}y_iy_j.
\]
Since \((w_i)_i=0\), then
\[
F(y)
=\sum_{i=1}^5y_i^2
  \left(\sum_{j=1}^5(w_i)_jy_j\right)
=\sum_{i=1}^5\sum_{j\ne i}
  (w_i)_jy_i^2y_j.
\]

Comparing the coefficients of \(y_i^3\)
in \(F=LQ\) gives \(q_{ii}=0\).
Hence \(Q(y)=\sum_{i<j}q_{ij}y_iy_j\).
Since \(F\) contains no monomial
\(y_iy_jy_k\) with three distinct
indices, comparison of these
coefficients in \(F=LQ\) gives
\(q_{ij}+q_{ik}+q_{jk}=0\) for distinct \(i,j,k\).

Set \(a_j=q_{1j}\) for \(j=2,3,4,5\).
Taking the triples \((1,j,k)\) gives
\(q_{jk}=-a_j-a_k\) for \(2\le j<k\le5\).
For distinct \(j,k,\ell\in\{2,3,4,5\}\), we have
\[
\begin{aligned}
0
&=q_{jk}+q_{j\ell}+q_{k\ell}\\
&=(-a_j-a_k)
  +(-a_j-a_\ell)
  +(-a_k-a_\ell)\\
&=-2(a_j+a_k+a_\ell).
\end{aligned}
\]
Thus
\[
\begin{cases}
a_2+a_3+a_4=0,\\
a_2+a_3+a_5=0,\\
a_2+a_4+a_5=0,\\
a_3+a_4+a_5=0.
\end{cases}
\]
Subtracting consecutive equations yields
\(a_4=a_5\), \(a_3=a_4\), and \(a_2=a_3\).
Therefore, \(a_2=a_3=a_4=a_5\) and \(3a_2=0\),
so \(a_2=a_3=a_4=a_5=0\).
It follows that \(q_{ij}=0\) for
all \(i<j\), and hence \(Q=F=0\).

Since \(F(y)=\sum_i\sum_{j\ne i}(w_i)_jy_i^2y_j\)
is the zero polynomial on \(\R^5\),
comparison of coefficients gives
\((w_i)_j=0\) whenever \(i\ne j\).
Together with \((w_i)_i=0\), this yields
\(w_i=0\) for \(1\le i\le5\).
Thus, we have shown that
\(dS_A(v)=dT_A(v)=0\), which implies that
\(v_i^+=Ku_i\), \(v_i^-=-Ku_i\), and \(K^{\mathsf T}=-K\).
Hence, \(ds_A(v)=2\sum_iw_i=0\).

Conversely, for every skew-symmetric
\(K\), the matrices
\(R(t)=\exp(tK)\) satisfy
\(R(t)^{\mathsf T}R(t)=I_4\),
\(R(0)=I_4\), and \(R'(0)=K\).
Since \(s(A)=0\), \(S(A)=\frac{5}{2}I_4\),
and \(T(A)=0\), orthogonal invariance gives
\[
\begin{aligned}
s(R(t)A)&=R(t)s(A)=0,\\
S(R(t)A)&=R(t)S(A)R(t)^{\mathsf T}
        =\frac{5}{2}I_4,\\
T(R(t)A)&=R(t)^{\otimes3}T(A)=0.
\end{aligned}
\]
Differentiating at \(t=0\) shows that
every velocity \((K\xi_i)_{i=1}^{10}\)
belongs to the common differential
kernel, where
\(A=(\xi_1,\ldots,\xi_{10})\).
Thus
\[
\ker d\mathcal F_A
=
\left\{
(K\xi_1,\ldots,K\xi_{10}):
K^{\mathsf T}=-K
\right\},
\]
where \(\mathcal F(X)=\left(s(X),S(X)-\frac{5}{2}I_4,T(X)\right)\).

We now prove the first inequality.
Suppose, to the contrary, that no
\(c,\varepsilon>0\) satisfy
\(D(X)\ge c\,d(X,\OA)^2\) whenever \(d(X,\OA)<\varepsilon\).
Taking \(c=\varepsilon=1/n\),
for each \(n\ge1\) we may choose
\(X_n\notin\OA\) such that
\(0<\delta_n=d(X_n,\OA)<\frac{1}{n}\) and
\(D(X_n)<\frac{\delta_n^2}{n}\).

Since \(\OA\) is compact, there exists
a nearest point in \(\OA\) to \(X_n\).
Applying an orthogonal transformation
and relabeling, which preserve \(D\)
and the distance to \(\OA\), we may
assume that this nearest point is
the fixed labeled tuple
\(A=(\xi_1,\ldots,\xi_{10})\).
Thus
\(\delta_n^2=\|X_n-A\|^2=\sum_{i=1}^{10}\|x_{n,i}-\xi_i\|^2\).

Let \(W_n=(X_n-A)/\delta_n\).
Then \(\|W_n\|=1\).
By compactness of the unit sphere
in \(\R^{40}\), after passing to a
subsequence we have
\(W_n\to W\) with \(\|W\|=1\).

Since \(\|x_{n,i}\|=\|\xi_i\|=1\),
\[
2\ip{\xi_i}{x_{n,i}-\xi_i}
=\|x_{n,i}\|^2-\|\xi_i\|^2
  -\|x_{n,i}-\xi_i\|^2=-\|x_{n,i}-\xi_i\|^2.
\]
Thus,
\[
\left|
\left\langle
\xi_i,\frac{x_{n,i}-\xi_i}{\delta_n}
\right\rangle
\right|
=\frac{\|x_{n,i}-\xi_i\|^2}
        {2\delta_n}
\le\frac{\delta_n}{2}
\to0.
\]
Passing to the limit gives
\(\ip{\xi_i}{W_i}=0\) for every \(i\).
Hence \(W\) is tangent to \(\mathcal M\)
at \(A\).

Next, let \(K^{\mathsf T}=-K\).
Since \(\exp(tK)\in O(4)\) and \(A\)
is a nearest orbit point to \(X_n\),
\(\sum_i\|x_{n,i}-\exp(tK)\xi_i\|^2\ge\sum_i\|x_{n,i}-\xi_i\|^2\)
for every real \(t\).
Thus the function on the left
has a minimum at \(t=0\).
Differentiating there gives
\[
0
=\left.\frac{d}{dt}
  \sum_i\|x_{n,i}-\exp(tK)\xi_i\|^2
  \right|_{t=0}
=-2\sum_i
  \ip{x_{n,i}-\xi_i}{K\xi_i}.
\]
Dividing by \(\delta_n\) and letting
\(n\to\infty\), we obtain
\(\sum_{i=1}^{10}\ip{W_i}{K\xi_i}=0\) for all skew-symmetric \(K\).
Thus \(W\) is orthogonal to every
infinitesimal rotation of \(A\).

On the other hand, by
\eqref{eq:defect},
\[
\begin{aligned}
D(X_n)
&=\frac{3}{2}\|s(X_n)\|^2+\frac{3}{2}
 \left\|S(X_n)-\frac{5}{2}I_4\right\|_F^2
 +\frac{1}{2}\|T(X_n)\|^2\\
&\ge\frac{1}{2}\|\mathcal F(X_n)\|^2.
\end{aligned}
\]
Therefore,
\(0\le\frac{\|\mathcal F(X_n)\|}{\delta_n}\le\frac{\sqrt{2D(X_n)}}{\delta_n}<\sqrt{\frac{2}{n}}\to0\).

Since \(\mathcal F\) is polynomial
in the coordinates of \(X\),
its Taylor expansion at \(A\) gives
\[
\begin{aligned}
\mathcal F(X_n)
&=\mathcal F(A)
  +d\mathcal F_A(X_n-A)
  +O(\|X_n-A\|^2)\\
&=\delta_n\,d\mathcal F_A(W_n)
  +O(\delta_n^2),
\end{aligned}
\]
where \(\mathcal F(A)=0\).
Dividing by \(\delta_n\) yields
\(\frac{\mathcal F(X_n)}{\delta_n}=d\mathcal F_A(W_n)+O(\delta_n)\).
Using \(\delta_n\to0\),
\(W_n\to W\), and
\(\mathcal F(X_n)/\delta_n\to0\),
we obtain \(d\mathcal F_A(W)=0\).

By the common-kernel calculation,
there exists a skew-symmetric matrix
\(K_0\) such that
\(W=(K_0\xi_1,\ldots,K_0\xi_{10})\).
But \(W\) is orthogonal to every
infinitesimal rotation. Taking
\(K=K_0\) gives
\[
0
=\sum_i\ip{W_i}{K_0\xi_i}
=\sum_i\|W_i\|^2
=\|W\|^2=1,
\]
a contradiction.

Hence there exist \(c,\varepsilon>0\)
such that
\(D(X)\ge c\,d(X,\OA)^2\) if \(d(X,\OA)<\varepsilon\).
Taking \(U=\{X\in\mathcal M:d(X,\OA)<\varepsilon\}\)
proves the first inequality.

We next prove the second inequality.
Fix \(\phi\in C^2([-1,1])\).
Extend \(\phi\) to a \(C^2\) function
on an open interval containing
\([-1,1]\), using its quadratic
Taylor polynomial at each endpoint.
This extension agrees with \(\phi\)
on \([-1,1]\) and allows us to apply
the ambient Taylor formula near \(A\).

For \(X=(x_1,\ldots,x_{10})\), the
ambient gradient with respect to
\(x_i\) is
\(\nabla_{x_i}H_\phi(X)=\sum_{j\ne i}\phi'(\ip{x_i}{x_j})x_j\).
At \(u_i\), the other nine points
of \(A\) have inner products
\(-1,-\frac{1}{4},\frac{1}{4}\) with \(u_i\).
Their corresponding vector sums are
\[
\begin{aligned}
\sum_{\ip{u_i}{x}=-1}x
&=-u_i,\\
\sum_{\ip{u_i}{x}=-1/4}x
&=\sum_{j\ne i}u_j=-u_i,\\
\sum_{\ip{u_i}{x}=1/4}x
&=-\sum_{j\ne i}u_j=u_i,
\end{aligned}
\]
where the sums are over
\(x\in A\setminus\{u_i\}\) and
\(\sum_{j=1}^5u_j=0\).

Therefore,
\[
\nabla_{u_i}H_\phi(A)
=-\phi'(-1)u_i
  -\phi'(-\frac{1}{4})u_i
  +\phi'(\frac{1}{4})u_i
=\gamma u_i,
\]
where
\(\gamma=-\phi'(-1)-\phi'(-\frac{1}{4})+\phi'(\frac{1}{4})\).
The same calculation at \(-u_i\)
gives \(\nabla_{-u_i}H_\phi(A)=-\gamma u_i\).
Thus, for the fixed labeling
\(A=(\xi_1,\ldots,\xi_{10})\),
\(\nabla_{x_i}H_\phi(A)=\gamma\xi_i\) for \(1\le i\le10\).

Let \(X\) be sufficiently close to \(A\).
Since \(\|x_i\|=\|\xi_i\|=1\),
\[
2\ip{\xi_i}{x_i-\xi_i}
=\|x_i\|^2-\|\xi_i\|^2
  -\|x_i-\xi_i\|^2
=-\|x_i-\xi_i\|^2.
\]
Hence the linear term in the
ambient Taylor expansion is
\[
\begin{aligned}
dH_{\phi,A}(X-A)
&=\sum_i
  \ip{\nabla_{x_i}H_\phi(A)}
     {x_i-\xi_i}\\
&=\gamma\sum_i\ip{\xi_i}{x_i-\xi_i}\\
&=-\frac{\gamma}{2}
  \sum_i\|x_i-\xi_i\|^2\\
&=-\frac{\gamma}{2}\|X-A\|^2.
\end{aligned}
\]

The extended function \(H_\phi\)
is \(C^2\) on an open neighborhood
of \(A\) in \((\R^4)^{10}\).
Choose \(\rho_\phi>0\) and
\(M_\phi\ge0\) such that
\(\|\nabla^2H_\phi(Y)\|_{\mathrm{op}}\le M_\phi\) for \(\|Y-A\|<\rho_\phi\).
For \(\|X-A\|<\rho_\phi\), Taylor's
formula gives
\[
H_\phi(X)-H_\phi(A)
=dH_{\phi,A}(X-A)+R_\phi(X),
\]
where \(|R_\phi(X)|\le\frac{M_\phi}{2}\|X-A\|^2\).
Therefore,
\[
\begin{aligned}
|H_\phi(X)-H_\phi(A)|
&\le
\left(\frac{|\gamma|}{2}
      +\frac{M_\phi}{2}\right)
\|X-A\|^2\\
&=C_{\phi,0}\|X-A\|^2,
\end{aligned}
\]
where \(C_{\phi,0}=\frac{|\gamma|+M_\phi}{2}\).
Since \(H_\phi\) is invariant under
orthogonal transformations and
relabeling, we may align a nearest
point of \(\OA\) with the fixed tuple \(A\).
Thus, for some \(\varepsilon_\phi>0\),
\(|H_\phi(X)-H_\phi(A)|\le C_{\phi,0}\,d(X,\OA)^2\)
whenever \(d(X,\OA)<\varepsilon_\phi\).

Finally, since \(\mathcal M\) is compact
and \(H_\phi\) is continuous,
\(B_\phi=\sup_{X\in\mathcal M}|H_\phi(X)|<\infty\).
For every \(X\in\mathcal M\),
\(|H_\phi(X)-H_\phi(A)|\le2B_\phi\).
If \(d(X,\OA)\ge\varepsilon_\phi\),
then
\[
|H_\phi(X)-H_\phi(A)|
\le2B_\phi
\le
\frac{2B_\phi}{\varepsilon_\phi^2}
d(X,\OA)^2.
\]
Therefore, choosing
\(C_\phi=\max\left\{C_{\phi,0},\frac{2B_\phi}{\varepsilon_\phi^2}\right\}\)
gives
\(|H_\phi(X)-H_\phi(A)|\le C_\phi\,d(X,\OA)^2\) for all \(X\in U\).
This proves the second inequality
and completes the proof.
\end{proof}

We now use Lemma~\ref{lem:rigidity} to obtain
a global energy comparison between $A$ and
all configurations in $\mathcal M$.

\begin{theorem}\label{thm:selection}
Let $\phi\in C^2([-1,1])$ and suppose $H_\phi(A)<H_\phi(O)$.
There exists a finite $K>0$ such that
\[
 H_\phi(A)-H_\phi(X)\le K D(X)\qquad(X\in\mathcal M),
\]
with equality only for $X\in\OA$.
\end{theorem}
\begin{proof}
Fix \(\phi\in C^2([-1,1])\) with
\(H_\phi(A)<H_\phi(O)\).
By Lemma~\ref{lem:rigidity}, there exist
an open neighborhood \(U\) of \(\OA\)
and constants \(c>0\), \(C\ge0\) such that
\(D(X)\ge c\,d(X,\OA)^2\) for all \(X\in U\),
and
\(|H_\phi(X)-H_\phi(A)|\le C\,d(X,\OA)^2\) for all \(X\in U\).
Since \(c>0\), we have
\(d(X,\OA)^2\le \frac{D(X)}{c}\), and hence, for every \(X\in U\),
\[
\begin{aligned}
H_\phi(A)-H_\phi(X)
&\le |H_\phi(A)-H_\phi(X)|\\
&\le C\,d(X,\OA)^2\\
&\le\frac{C}{c}D(X).
\end{aligned}
\]
We next consider configurations outside \(U\).
Let
\(Q=\{X\in\mathcal M\setminus U:H_\phi(X)\le H_\phi(A)\}\).
Since \(\mathcal M=(S^3)^{10}\) is compact,
\(U\) is open in \(\mathcal M\), and
\(H_\phi\) is continuous, \(Q\) is a
closed subset of \(\mathcal M\).
Hence \(Q\) is compact.

We claim that
\(D(X)>0\) for all \(X\in Q\).
Suppose that some \(X\in Q\)
satisfies \(D(X)=0\).
By Lemma~\ref{lem:defect},
\(X\) is congruent to \(A\) or \(O\).
If \(X\cong A\), then \(X\in\OA\subseteq U\),
contrary to \(X\in\mathcal M\setminus U\).
If \(X\cong O\), the invariance of \(H_\phi\)
under orthogonal transformations and
relabeling gives
\(H_\phi(X)=H_\phi(O)>H_\phi(A)\),
contrary to the definition of \(Q\).
Thus \(D(X)>0\) for every \(X\in Q\).

Suppose first that \(Q\ne\varnothing\).
Since \(D\) and \(H_\phi\) are continuous
and \(Q\) is compact, we have
$\eta=\min_{X\in Q}D(X)$ and $B=\max_{X\in Q}
\bigl(H_\phi(A)-H_\phi(X)\bigr)$
are well defined and finite.
Moreover, \(D(X)>0\) on \(Q\), so
\(\eta>0\). By the definition of \(Q\),
we also have \(B\ge0\).
For every \(X\in Q\),
\(0\le H_\phi(A)-H_\phi(X)\le B\), and \(D(X)\ge\eta\).
Since \(\eta>0\), it follows that
\[
H_\phi(A)-H_\phi(X)
\le B
=\frac{B}{\eta}\eta
\le\frac{B}{\eta}D(X).
\]
Choose
\(K>\max\left\{\frac{C}{c},\frac{B}{\eta},0\right\}\).
Then \(K\) is finite and positive, and
\[
\begin{aligned}
H_\phi(A)-H_\phi(X)
&\le\frac{C}{c}D(X)
\le KD(X)
 ~\text{for}~X\in U,\\
H_\phi(A)-H_\phi(X)
&\le\frac{B}{\eta}D(X)
\le KD(X)
~\text{for}~X\in Q.
\end{aligned}
\]
If \(Q=\varnothing\), we simply choose
\(K>\max\left\{\frac{C}{c},0\right\}\).
The estimate on \(U\) remains valid,
and no estimate on \(Q\) is needed.

It remains to prove the inequality
for all other configurations and
determine its equality cases.
First, if \(X\in\OA\), then \(X\cong A\).
By orthogonal and relabeling invariance,
\(H_\phi(X)=H_\phi(A)\) and \(D(X)=D(A)=0\).
Thus \(H_\phi(A)-H_\phi(X)=KD(X)=0\),
so equality holds on \(\OA\).
Now suppose \(X\notin\OA\).
If \(H_\phi(X)>H_\phi(A)\), then
\(H_\phi(A)-H_\phi(X)<0\le KD(X)\),
where \(D(X)\ge0\) follows from
Lemma~\ref{lem:defect}.
Hence the inequality is strict.
It remains to consider
\(X\notin\OA\) with \(H_\phi(X)\le H_\phi(A)\).
We first show that \(D(X)>0\).
Otherwise, Lemma~\ref{lem:defect}
would imply \(X\cong A\) or \(X\cong O\).
The first possibility contradicts
\(X\notin\OA\), while the second gives
\(H_\phi(X)=H_\phi(O)>H_\phi(A)\),
contrary to our assumption.
Therefore \(D(X)>0\).

If \(X\in U\), then \(K>\frac{C}{c}\) means that
\[
H_\phi(A)-H_\phi(X)
\le\frac{C}{c}D(X)
<KD(X).
\]
If \(X\notin U\), then
\(H_\phi(X)\le H_\phi(A)\) implies that
\(X\in Q\). Thus,
\(Q\ne\varnothing\), and the choice
\(K>\frac{B}{\eta}\) gives
\[
H_\phi(A)-H_\phi(X)
\le\frac{B}{\eta}D(X)
<KD(X).
\]

Thus
\(H_\phi(A)-H_\phi(X)\le KD(X)\) for every \(X\in\mathcal M\),
and the inequality is strict whenever
\(X\notin\OA\).
Equality holds precisely for
\(X\in\OA\), completing the proof.
\end{proof}

We now apply Theorem~\ref{thm:selection}
to prove the global optimality of $A$
for sufficiently small positive $\lambda$.

\begin{proof}[Proof of Theorem~\ref{thm:global}]
Fix an integer \(k\ge14\) and let
\(\phi(t)=(1+t)^k\) for \(t\in[-1,1]\).
Since \(\phi\) is a polynomial, we have
\(\phi\in C^2([-1,1])\), and then
\[
H_\phi(X)
=\sum_{i<j}\phi(\ip{x_i}{x_j})
=\sum_{i<j}(1+\ip{x_i}{x_j})^k
=M_k(X).
\]

By Lemma~\ref{lem:allk},
\(o_k>a_k\) for every \(k\ge14\).
Since \(M_k(A)=a_k\) and \(M_k(O)=o_k\),
we have \(H_\phi(A)=a_k<o_k=H_\phi(O)\).
Thus the assumptions of
Theorem~\ref{thm:selection} are satisfied.
Applying that theorem, we obtain a
finite constant \(K_k>0\) such that
\(M_k(A)-M_k(X)\le K_kD(X)\) for every \(X\in\mathcal M\),
with equality if and only if
\(X\in\OA\).
That is, \(K_kD(X)+M_k(X)-M_k(A)\ge0\) for every \(X\in\mathcal M\),
and \(K_kD(X)+M_k(X)-M_k(A)>0\) for every \(X\notin\OA\).

We now consider the energy
\(E_{k,\lambda}=M_3+\lambda M_k\),
where \(0<\lambda\le\frac{1}{K_k}\).
Since \(M_3(A)=\frac{95}{2}\) and
\(D(X)=M_3(X)-\frac{95}{2}\), we obtain
\[
\begin{aligned}
E_{k,\lambda}(X)-E_{k,\lambda}(A)
&=M_3(X)+\lambda M_k(X)
  -M_3(A)-\lambda M_k(A)\\
&=M_3(X)-\frac{95}{2}
  +\lambda\bigl(M_k(X)-M_k(A)\bigr)\\
&=D(X)+\lambda\bigl(M_k(X)-M_k(A)\bigr)\\
&=D(X)-\lambda K_kD(X)+\lambda K_kD(X)
  +\lambda\bigl(M_k(X)-M_k(A)\bigr)\\
&=(1-\lambda K_k)D(X)+\lambda
  \bigl(K_kD(X)+M_k(X)-M_k(A)\bigr).
\end{aligned}
\]
Since \(0<\lambda\le\frac{1}{K_k}\)
and \(K_k>0\), we have
\(0<\lambda K_k\le1\) and \(1-\lambda K_k\ge0\).
Moreover, Lemma~\ref{lem:defect} implies that
\(D(X)\ge0\) for every \(X\in\mathcal M\).
Hence \((1-\lambda K_k)D(X)\ge0\).

On the other hand, by
Theorem~\ref{thm:selection}, we have
\(K_kD(X)+M_k(X)-M_k(A)\ge0\).
Since \(\lambda>0\), it follows that
\(\lambda\bigl(K_kD(X)+M_k(X)-M_k(A)\bigr)\ge0\).
Thus, \(E_{k,\lambda}(X)-E_{k,\lambda}(A)\ge0\) for every \(X\in\mathcal M\).
Thus \(A\) is a global minimizer of
\(M_3+\lambda M_k\) on \(\mathcal M\).
It remains to establish uniqueness
up to congruence.

Suppose \(X\notin\OA\).
By
Theorem~\ref{thm:selection}, we have
\(K_kD(X)+M_k(X)-M_k(A)>0\).
Since \(\lambda>0\) and
\((1-\lambda K_k)D(X)\ge0\),
it means that
\[
\begin{aligned}
E_{k,\lambda}(X)-E_{k,\lambda}(A)
&=(1-\lambda K_k)D(X)+\lambda
  \bigl(K_kD(X)+M_k(X)-M_k(A)\bigr)\\
&\ge\lambda
  \bigl(K_kD(X)+M_k(X)-M_k(A)\bigr)\\
&>0.
\end{aligned}
\]
When
\(\lambda=\frac{1}{K_k}\),
we have \(1-\lambda K_k=0\), but
\[
E_{k,1/K_k}(X)-E_{k,1/K_k}(A)
=\frac{1}{K_k}
  \bigl(K_kD(X)+M_k(X)-M_k(A)\bigr)
>0.
\]

If \(X\in\OA\), then
\(X\) is congruent to \(A\).
Since each \(M_j\) is invariant under
orthogonal transformations and
relabeling, we have \(M_3(X)=M_3(A)\) and \(M_k(X)=M_k(A)\).
Therefore, \(E_{k,\lambda}(X)=E_{k,\lambda}(A)\).

Hence \(E_{k,\lambda}(X)\ge E_{k,\lambda}(A)\) for every \(X\in\mathcal M\), and \(E_{k,\lambda}(X)=E_{k,\lambda}(A)\) if and only if \(X\in\OA\).
Thus \(A\) uniquely minimizes
\(M_3+\lambda M_k\), up to congruence,
for every \(0<\lambda\le\frac{1}{K_k}\).
\end{proof}

\end{document}